\documentclass[11pt,a4paper]{amsart}
\usepackage[utf8]{inputenc}
\usepackage[T1]{fontenc}
\usepackage{amsmath,amssymb,amsthm,mathtools}
\usepackage[margin=2.7cm]{geometry}
\usepackage{enumitem}
\usepackage[colorlinks=true,linkcolor=blue,citecolor=blue,urlcolor=blue]{hyperref}

\usepackage{setspace}
\newtheorem{theorem}{Theorem}[section]
\newtheorem{lemma}[theorem]{Lemma}

\newtheorem{corollary}[theorem]{Corollary}
\theoremstyle{definition}
\newtheorem{definition}[theorem]{Definition}
\theoremstyle{remark}
\newtheorem{remark}[theorem]{Remark}
\newtheorem{problem}[theorem]{Problem}
\numberwithin{equation}{section}

\newcommand{\R}{\mathbb{R}}
\newcommand{\N}{\mathbb{N}}
\newcommand{\D}{\mathbb{R}^{m,N}_{+}}
\newcommand{\cD}{\overline{\mathbb{R}^{m,N}_{+}}}
\newcommand{\dmu}{d\mu_\gamma}
\newcommand{\FB}{\mathcal{F}_{B}}
\newcommand{\Hn}{\mathcal{H}}
\newcommand{\E}{\mathbb{E}}
\newcommand{\norm}[1]{\left\Vert #1\right\Vert}

\title[Christ--Journ\'e commutators for Laplace--Bessel operators]{Christ--Journ\'e commutators associated with Laplace--Bessel operators}

\author{Ismail Ekincioglu}
\address{Department of Mathematics, \.{I}stanbul Medeniyet University, \.{I}stanbul, T\"urkiye}
\email{ismail.ekincioglu@medeniyet.edu.tr}


\begin{document}

\begin{abstract}
On $\R^m\times(0,\infty)^N$ we consider the Laplace--Bessel operator
\[
\Delta_\gamma=\Delta_{x'}+\sum_{i=1}^N\Big(\partial_{x_i''}^2+\frac{\gamma_i}{x_i''}\partial_{x_i''}\Big),\qquad\gamma\in(0,\infty)^N .
\]
It contains both the classical Laplace--Bessel operator ($N=1$) and the multi-axial Bessel operator ($m=0$). 
We introduce the associated higher order Christ--Journ\'e commutators. The natural definition lets 
the generalized translation act on the whole Christ--Journ\'e kernel, so the segment averages become averages 
along curves depending on the angular variables of the translation. If all $\gamma_i$ are integers, a lifting 
to Euclidean space shows that these operators are bounded on $L^p(\prod_ix_i''^{\gamma_i}dx)$, $1<p<\infty$, 
and, by a recent theorem of Lai, of weak type $(1,1)$, for arbitrary bounded coefficients. For arbitrary $\gamma$, 
$m\ge1$, and coefficients depending only on the Euclidean variables, we prove $L^2$ bounds by a partial Hankel transform. 
We then prove the weak type $(1,1)$ bound and $L^p$ bounds. The main new ingredient is a mixed version of 
Lai's local square estimate for smoothed segment averages. As a consequence, commutators of 
$B$-singular integrals with Lipschitz functions of the Euclidean variables satisfy the same bounds.
\end{abstract}

\maketitle

\section{Introduction}

\subsection{Christ--Journ\'e commutators}
Let $\kappa$ be a Calder\'on--Zygmund convolution kernel on $\R^d$ and $a_1,\dots,a_l\in L^\infty(\R^d)$. 
The $l$th order Christ--Journ\'e commutator is given, away from the support of $f$, by
\begin{equation}\label{eq:CJ}
T[a_1,\dots,a_l]f(x)=\int_{\R^d}\kappa(x-y)\prod_{i=1}^lm_{x,y}a_i\,f(y)\,dy,\qquad m_{x,y}a=\int_0^1a\big(y+t(x-y)\big)\,dt .
\end{equation}
For $d=1$ and $a_i=A'$ these are the Calder\'on commutators. Christ and Journ\'e \cite{ChristJourne87} proved 
$L^p$ bounds for $1<p<\infty$ in every dimension and asked whether these operators are of weak type $(1,1)$. 
The first-order case was settled by Grafakos and Honz\'ik \cite{GrafakosHonzik12} in the plane and by 
Seeger \cite{Seeger14} in all dimensions. The higher order case was settled recently by Lai \cite{Lai26}. 
Seeger, Smart and Street \cite{SeegerSmartStreet19} developed a general theory of the associated multilinear forms.

\subsection{Laplace--Bessel operators}
Let $m\ge0$ and $N\ge1$ be integers, $n=m+N\ge2$, and $\gamma=(\gamma_1,\dots,\gamma_N)\in(0,\infty)^N$. 
Write $x=(x',x'')$ with $x'\in\R^m$ and $x''\in(0,\infty)^N$, and put
\[
\D=\R^m\times(0,\infty)^N,\qquad\dmu(x)=\prod_{i=1}^N(x_i'')^{\gamma_i}\,dx,\qquad|\gamma|=\sum_i\gamma_i,\qquad Q_\gamma=n+|\gamma| .
\]
Two cases are classical:
\begin{itemize}
\item $m=n-1$, $N=1$: the Laplace--Bessel operator, with the generalized translation of Levitan 
and Kipriyanov--Klyuchantsev \cite{Levitan51,KipriyanovKlyuchantsev70}. Here $B$-singular integrals, 
$B$-potentials and higher order Riesz--Bessel transforms have been studied extensively \cite{EkinciogluOzkin97,EkinciogluSerbetci05,Guliyev03}.
\item $m=0$: the multi-axial Bessel setting, in which every variable carries a Bessel structure; 
see e.g.\ \cite{Bui25} and the references there.
\end{itemize}
The segment average $m_{x,y}a$ depends on $x$ and $y$ separately. Therefore the Christ--Journ\'e kernel 
cannot be translated simply by replacing $\kappa(x-y)$ with $T^yK(x)$. In Definition~\ref{def:CJB} 
we let the generalized translation act on the whole kernel. The segments then become curves
\[
t\mapsto\Big(y'+t(x'-y'),\ \big(|t\,x_i''+(1-t)\,y_i''e^{i\alpha_i}|\big)_{i=1}^N\Big),\qquad\alpha\in[0,\pi]^N,
\]
averaged with respect to the angular measure of the translation. For integer $\gamma_i$ these are exactly 
the Euclidean Christ--Journ\'e commutators acting on functions that are radial in each block of a lifted space (Lemma~\ref{lem:lifting}).

\subsection{Main results}
Let $K$ satisfy the Bessel analogues \eqref{K1}--\eqref{K3} of the standard size, smoothness and $L^2$ conditions.
\begin{itemize}[leftmargin=*]
\item Theorem~\ref{thm:integer}: if all $\gamma_i\in\N$, then for every $m\ge0$ and all 
$a_i\in L^\infty(\D)$ the operators are bounded on $L^p_\gamma$, $1<p<\infty$, and of weak type $(1,1)$.
\item Theorem~\ref{thm:L2}: for every $\gamma\in(0,\infty)^N$, every $m\ge1$ and $a_i=a_i(x')$, 
there is an operator associated with the kernel which is bounded on $L^2_\gamma$.
\item Theorem~\ref{thm:weak}: under the same assumptions, every such operator is of weak type $(1,1)$ 
with respect to $\mu_\gamma$, and hence bounded on $L^p_\gamma$, $1<p<\infty$ (Corollary~\ref{cor:Lp}).
\item Corollary~\ref{cor:commutator}: the same bounds hold for commutators $[A,T_L]$ of $B$-singular integrals with Lipschitz functions $A=A(x')$.
\end{itemize}
For $m=n-1$ and $N=1$, the results above specialize to the classical Laplace--Bessel operator. 
The reader may keep this case in mind throughout.

\subsection{Methods}
For $a_i=a_i(x')$, the $L^2$ bound comes from a partial Hankel transform in all Bessel variables. 
It reduces the operator to a family of Euclidean Christ--Journ\'e commutators on $\R^m$, with kernels satisfying 
the Christ--Journ\'e conditions uniformly. The weak type bound follows the scheme of Lai \cite{Lai26}, 
with two changes. First, the dyadic pieces $T^yK_j$ are supported in balls rather than annuli (Lemma~\ref{lem:pieces}). 
Second, Lai's local square estimate is replaced by a mixed version (Lemma~\ref{lem:mixed}). In it, 
the segment averages and the Fourier analysis live in $\R^m$, while the cubes, the bad functions 
and the measure live in $(\D,\mu_\gamma)$. Two new features appear there: short segments, 
and a disjointness argument in the Bessel variables.

For general coefficients and non-integer $\gamma$, all known proofs of the $L^2$ bound rest 
on the translation invariance of segment averages \cite[Lemma 3]{ChristJourne87}, \cite[Theorem 7.1]{SeegerSmartStreet19}. 
A Bessel substitute, which takes into account the lifted distance, is formulated in Section~\ref{sec:open}.

\subsection*{Organization}
Section~\ref{sec:prelim} contains preliminaries and definitions. Section~\ref{sec:integer} 
treats integer $\gamma$. Section~\ref{sec:L2} proves the $L^2$ bound. Section~\ref{sec:pieces} 
treats the dyadic pieces. Section~\ref{sec:mixed} proves the mixed local estimate. Section~\ref{sec:weak} 
proves the weak type bound, and Section~\ref{sec:Lp} derives the consequences. Section~\ref{sec:open} contains open problems.

Throughout, $A\lesssim B$ means $A\le CB$ with $C$ depending only on $m,N,\gamma,l,\varepsilon$ and fixed cutoffs.

\section{Preliminaries}\label{sec:prelim}

\subsection{Measure}
Balls $B(y,r)$ are taken relative to $\cD=\R^m\times[0,\infty)^N$. Let $\mu_N$ denote 
the measure $\prod_is_i^{\gamma_i}ds$ on $[0,\infty)^N$. For a box $Q=Q'\times Q''$ with $Q'\subset\R^m$ 
and $Q''\subset[0,\infty)^N$ we have $\mu_\gamma(Q)=|Q'|\,\mu_N(Q'')$. (If $m=0$, $Q'$ and $|Q'|$ are omitted.)

\begin{lemma}\label{lem:ball}
For $y\in\cD$ and $r>0$,
\[
\mu_\gamma(B(y,r))\simeq r^n\prod_{i=1}^N(y_i''+r)^{\gamma_i}.
\]
In particular $(\cD,|\cdot|,\mu_\gamma)$ is a space of homogeneous type \cite{CoifmanWeiss71}.
\end{lemma}

\begin{proof}
Upper bound: $B(y,r)$ is contained in a product of intervals of length $2r$. For the $i$th Bessel variable, 
$\int_{\max(0,y_i''-r)}^{y_i''+r}s^{\gamma_i}ds\le2r(y_i''+r)^{\gamma_i}$. Lower bound: 
$B(y,r)$ contains the box $\{|x'-y'|_\infty<r/(4\sqrt n)\}\times\prod_i[y_i''+\tfrac r{8\sqrt n},\,y_i''+\tfrac r{4\sqrt n}]$, 
whose measure is $\gtrsim r^n\prod_i(y_i''+r)^{\gamma_i}$.
\end{proof}

\subsection{Generalized translation and transforms}
For $a,b\ge0$ and $\alpha\in[0,\pi]$ let $(a,b)_\alpha=\sqrt{a^2-2ab\cos\alpha+b^2}=|a-b\,e^{i\alpha}|$. 
For $x'',y''\in[0,\infty)^N$ and $\alpha\in[0,\pi]^N$ let $(x'',y'')_\alpha=\big((x_i'',y_i'')_{\alpha_i}\big)_{i=1}^N$, and
\[
d\nu_\gamma(\alpha)=c_\gamma\prod_{i=1}^N\sin^{\gamma_i-1}\alpha_i\,d\alpha_i,
\qquad c_\gamma=\pi^{-N/2}\prod_{i=1}^N\frac{\Gamma\big(\frac{\gamma_i+1}2\big)}{\Gamma\big(\frac{\gamma_i}2\big)} .
\]
Then $\nu_\gamma$ is a probability measure on $[0,\pi]^N$. For each $i$, $b\mapsto(a,b)_{\alpha_i}$ is $1$-Lipschitz, and
\begin{equation}\label{eq:rho}
\big|\big(x'-y',(x'',y'')_\alpha\big)\big|^2=|x-y|^2+2\sum_{i=1}^Nx_i''y_i''(1-\cos\alpha_i)\ \ge\ |x-y|^2 .
\end{equation}
The generalized translation is
\[
T^yf(x)=\int_{[0,\pi]^N}f\big(x'-y',(x'',y'')_\alpha\big)\,d\nu_\gamma(\alpha),
\]
and 
$$f\otimes g(x)=\int T^yf(x)g(y)\,\dmu(y)$$ 
is the $B$-convolution. Let $\nu_i=\frac{\gamma_i-1}2$ and let 
$j_{\nu_i}$ be the normalized Bessel functions. 
The Fourier--Bessel transform and the Hankel transform in the Bessel variables are
\begin{align*}
&\FB f(\xi)=\int_{\D}f(x)\,e^{-ix'\cdot\xi'}\prod_ij_{\nu_i}(x_i''\xi_i'')\,\dmu(x),\\
&\Hn g(\xi'')=\int_{(0,\infty)^N}g(s)\prod_ij_{\nu_i}(s_i\xi_i'')\,d\mu_N(s).	
\end{align*}
We use the following standard facts, which follow from the one-dimensional theory by taking products \cite{Levitan51,KipriyanovKlyuchantsev70}:
\begin{enumerate}[label=(F\arabic*)]
\item\label{F1} $\FB$ and $\Hn$ are, up to constants, unitary on $L^2_\gamma$ and $L^2(\mu_N)$.
\item\label{F2} $\Hn(k\otimes''g)=\Hn k\cdot\Hn g$ for $k\in L^1(\mu_N)$ and $g\in L^1\cap L^2(\mu_N)$, where $\otimes''$ is the $B$-convolution in the Bessel variables.
\item\label{F3} $T^y$ is a positive contraction on $L^p_\gamma$, $1\le p\le\infty$, and $\int T^yh\,\dmu=\int h\,\dmu$ for $h\ge0$.
\item\label{F4} If $u$ is a tempered distribution, even in each $x_i''$, with $\FB u\in L^\infty$, 
and $w\in C_c^\infty(\R^n)$ is radial, then $\FB(uw)=c\,\FB u\otimes\FB w$. 
Consequently 
$$\norm{\FB(uw)}_\infty\le c\norm{\FB u}_\infty\norm{\FB w}_{L^1_\gamma}.$$
\end{enumerate}

\subsection{Kernels}
Let $K$ be a function on $\R^n\setminus\{0\}$, even in each $z_i''$, and let $A<\infty$ and $0<\varepsilon\le1$ be such that
\begin{align}
&|K(z)|\le A|z|^{-Q_\gamma}\qquad(z\ne0),\tag{K1}\label{K1}\\
&|K(z+v)-K(z)|\le A|v|^\varepsilon|z|^{-Q_\gamma-\varepsilon}\qquad(0<2|v|\le|z|,\ z'',z''+v''\in[0,\infty)^N),\tag{K2}\label{K2}\\
&\norm{\FB K}_\infty\le A,\tag{K3}\label{K3}
\end{align}
where in \eqref{K3} $K$ is a tempered distribution, even in each $z_i''$, which coincides 
with the function $K$ away from the origin. Fix a radial $\phi\in C_c^\infty(\R^n)$ with $0\le\phi\le1$, 
$\phi=1$ on $\{|z|\le1\}$ and $\phi=0$ on $\{|z|\ge6/5\}$. For $0<\delta$ and $N_\ast\ge2\delta$ put
\[
K^{\delta,N_\ast}=K\big(\phi(\cdot/N_\ast)-\phi(\cdot/\delta)\big).
\]

\begin{lemma}\label{lem:trunc}
The kernels $K^{\delta,N_\ast}$ satisfy \eqref{K1}--\eqref{K3} with constant $CA$, where $C$ is independent of $\delta$ and $N_\ast$.
\end{lemma}

\begin{proof}
\eqref{K1} is clear. For \eqref{K2}, write $\psi=\phi(\cdot/N_\ast)-\phi(\cdot/\delta)$ and
\[
K^{\delta,N_\ast}(z+v)-K^{\delta,N_\ast}(z)=(K(z+v)-K(z))\psi(z+v)+K(z)(\psi(z+v)-\psi(z)).
\]
Use $|\nabla\psi(w)|\lesssim|w|^{-1}$. For \eqref{K3}, 
note that $K^{\delta,N_\ast}=K\phi(\cdot/N_\ast)-K\phi(\cdot/\delta)$, 
and apply \ref{F4} together with the dilation invariance of $\norm{\FB\phi(\cdot/r)}_{L^1_\gamma}$.
\end{proof}

\subsection{Curved segment averages and the operators}
For $x,y\in\cD$, $\alpha\in[0,\pi]^N$ and $t\in[0,1]$ put
\[
z^\alpha_t(x,y)=\Big(y'+t(x'-y'),\ \big(|t\,x_i''+(1-t)\,y_i''e^{i\alpha_i}|\big)_{i=1}^N\Big),\qquad
m^\alpha_{x,y}a=\int_0^1a\big(z^\alpha_t(x,y)\big)\,dt .
\]
Then $z^\alpha_0=y$, $z^\alpha_1=x$, and for $\alpha=0$ the curve is the straight segment.

\begin{definition}\label{def:CJB}
For $a_1,\dots,a_l\in L^\infty(\D)$, the Bessel--Christ--Journ\'e kernel is
\[
\mathcal K_a(x,y)=\int_{[0,\pi]^N}K\big(x'-y',(x'',y'')_\alpha\big)\prod_{i=1}^lm^\alpha_{x,y}a_i\,d\nu_\gamma(\alpha),\qquad x\ne y .
\]
A bounded operator $T$ on $L^2_\gamma$ is \emph{associated with} $\mathcal K_a$ if
\[
\langle Tf,g\rangle=\iint\mathcal K_a(x,y)f(y)\overline{g(x)}\,\dmu(y)\,\dmu(x)
\]
for all $f,g\in L^2_\gamma$ with compact and disjoint supports in $\cD$. The integral converges absolutely, since \eqref{K1} and \eqref{eq:rho} give $|\mathcal K_a(x,y)|\le A|x-y|^{-Q_\gamma}\prod_i\norm{a_i}_\infty$. Such operators are denoted $T_B[a_1,\dots,a_l]$.
\end{definition}

\begin{remark}\label{rem:basic}
\begin{enumerate}[label=(\alph*)]
\item If all $a_i\equiv1$, then $\mathcal K_1(x,y)=T^yK(x)$, the kernel of a $B$-singular integral.
\item In general $\mathcal K_a(x,y)\ne T^yK(x)\prod_im_{x,y}a_i$, because $m^\alpha_{x,y}a_i$ depends on $\alpha$.
\item If $m\ge1$ and $a_i=a_i(x')$ for all $i$, then $m^\alpha_{x,y}a_i=m_{x',y'}a_i$ is the Euclidean segment average in $\R^m$, and
\begin{equation}\label{eq:factor}
\mathcal K_a(x,y)=\prod_{i=1}^lm_{x',y'}a_i\cdot T^yK(x).
\end{equation}
\item Two associated operators differ by an operator whose kernel vanishes off the diagonal. All estimates below hold for every associated operator with the stated $L^2$ bound.
\end{enumerate}
\end{remark}

\section{Integer \texorpdfstring{$\gamma$}{gamma}: lifting}\label{sec:integer}

Let all $\gamma_i\in\N$, $d=Q_\gamma$, and write $X=(X',X_1,\dots,X_N)\in\R^m\times\prod_i\R^{\gamma_i+1}$. Define the lift $(\Lambda f)(X)=f\big(X',|X_1|,\dots,|X_N|\big)$, and let $\sigma_\gamma=\prod_i|S^{\gamma_i}|$. Polar coordinates in each block give
\begin{equation}\label{eq:lift-norm}
\norm{\Lambda f}_{L^p(\R^d)}=\sigma_\gamma^{1/p}\norm f_{L^p_\gamma},\qquad\big|\{|\Lambda f|>\lambda\}\big|=\sigma_\gamma\,\mu_\gamma(\{|f|>\lambda\}).
\end{equation}
Put $\tilde K=\sigma_\gamma^{-1}\Lambda K$ and $\tilde a_i=\Lambda a_i$.

\begin{lemma}\label{lem:kernel-lift}
The kernel $\tilde K$ satisfies the conditions of \cite{ChristJourne87,Lai26} on $\R^d$ with constant $CA$, and
\[
\widehat{\tilde K}(\xi',\zeta_1,\dots,\zeta_N)=\FB K\big(\xi',|\zeta_1|,\dots,|\zeta_N|\big).
\]
\end{lemma}

\begin{proof}
Size: $|(Z',|Z_1|,\dots,|Z_N|)|=|Z|$. Smoothness: put $w=(Z',(|Z_i|)_i)$ and $u=(V',(|Z_i+V_i|-|Z_i|)_i)$. Then $|u|\le|V|$, and \eqref{K2} applies. 
Fourier transform: use polar coordinates in each block and 
$$\int_{S^{\gamma_i}}e^{-ir\omega\cdot\zeta}\,d\sigma=|S^{\gamma_i}|\,j_{\nu_i}(r|\zeta|).$$
\end{proof}

\begin{lemma}\label{lem:lifting}
For $X$ outside the support of $\Lambda f$,
\[
T[\tilde a](\Lambda f)(X)=\int_{\D}\mathcal K_a\big((X',|X_1|,\dots,|X_N|),y\big)f(y)\,\dmu(y),
\]
where $T[\tilde a]$ is the Euclidean commutator \eqref{eq:CJ} on $\R^d$ with kernel $\tilde K$.
\end{lemma}

\begin{proof}
All objects are invariant under $\prod_iO(\gamma_i+1)$, so we may take $X_i=x_i''e_1$. Write $Y_i=y_i''\omega_i$ with $\omega_i\in S^{\gamma_i}$ and $\cos\alpha_i=\omega_i\cdot e_1$. Then $|X_i-Y_i|=(x_i'',y_i'')_{\alpha_i}$, and the $i$th block of $Y+t(X-Y)$ has norm $|t\,x_i''+(1-t)\,y_i''e^{i\alpha_i}|$. 
Finally 
$$\int_{S^{\gamma_i}}g(\alpha_i)\,d\sigma=|S^{\gamma_i}|\int g\,d\nu_{\gamma_i},$$
because $c_{\gamma_i}=|S^{\gamma_i-1}|/|S^{\gamma_i}|$.
\end{proof}

\begin{theorem}\label{thm:integer}
Let $m\ge0$, let all $\gamma_i\in\N$, let $K$ satisfy \eqref{K1}--\eqref{K3}, and let $a_i\in L^\infty(\D)$. Then the operator defined by $\Lambda(T_B[a]f)=T[\tilde a]\Lambda f$ is associated with $\mathcal K_a$. It is bounded on $L^p_\gamma$, $1<p<\infty$, and of weak type $(1,1)$ with respect to $\mu_\gamma$, with constants $CA\prod_i\norm{a_i}_\infty$.
\end{theorem}

\begin{proof}
Since $T[\tilde a]\Lambda f$ is block radial, the operator is well defined. Note that $d=m+\sum_i(\gamma_i+1)\ge2$. Combine Lemmas~\ref{lem:kernel-lift} and~\ref{lem:lifting}, \eqref{eq:lift-norm}, the $L^p$ theorem of \cite{ChristJourne87} (see also \cite[Theorem 1.1]{SeegerSmartStreet19}), and \cite[Theorem 1.1]{Lai26}.
\end{proof}

\section{The \texorpdfstring{$L^2$}{L2} bound for coefficients depending on \texorpdfstring{$x'$}{x'}}\label{sec:L2}

In Sections~\ref{sec:L2}--\ref{sec:Lp} we assume $m\ge1$. For a kernel $G$ satisfying \eqref{K1}--\eqref{K2} and $\xi''\in(0,\infty)^N$ put
\[
G_{\xi''}(z')=\Hn\big[G(z',\cdot)\big](\xi'')=\int_{(0,\infty)^N}G(z',s)\prod_ij_{\nu_i}(s_i\xi_i'')\,d\mu_N(s),\qquad z'\in\R^m\setminus\{0\}.
\]
The integral converges absolutely, since $|j_{\nu_i}|\le1$ and
\[
\int_{(0,\infty)^N}(|z'|^2+|s|^2)^{-Q_\gamma/2}\,d\mu_N(s)=C|z'|^{-m}
\]
is finite precisely because $Q_\gamma-|\gamma|-N=m\ge1$.

\begin{lemma}\label{lem:fibers}
If $G$ satisfies \eqref{K1}--\eqref{K3} with constant $A$, then the kernels $G_{\xi''}$ satisfy the Christ--Journ\'e conditions on $\R^m$ with constant $CA$, uniformly in $\xi''$.
\end{lemma}

\begin{proof}
Size: this is the integral above. Smoothness: if $2|v'|\le|z'|$, then $2|(v',0)|\le|(z',s)|$, and \eqref{K2} gives the bound
\[
A|v'|^\varepsilon\int(|z'|^2+|s|^2)^{-(Q_\gamma+\varepsilon)/2}\,d\mu_N(s)=CA|v'|^\varepsilon|z'|^{-m-\varepsilon}.
\]
Fourier transform: $\widehat{G_{\xi''}}(\xi')=\FB G(\xi',\xi'')$.
\end{proof}

\begin{theorem}\label{thm:L2}
Let $m\ge1$, $\gamma\in(0,\infty)^N$, let $K$ satisfy \eqref{K1}--\eqref{K3}, and let $a_i\in L^\infty(\R^m)$, regarded as functions on $\D$ independent of $x''$. Then there exists an operator $T_B[a]$ associated with $\mathcal K_a$ such that
\[
\norm{T_B[a]}_{L^2_\gamma\to L^2_\gamma}\le CA\prod_i\norm{a_i}_\infty .
\]
\end{theorem}

\begin{proof}
For $0<\delta$ and $N_\ast\ge2\delta$ let $T^{\delta,N_\ast}$ be the operator with kernel
\[
\mathcal K^{\delta,N_\ast}_a(x,y)=\prod_im_{x',y'}a_i\cdot T^yK^{\delta,N_\ast}(x).
\]
Since $K^{\delta,N_\ast}$ is bounded with compact support, \ref{F3} gives 
$$\sup_y\int|\mathcal K^{\delta,N_\ast}_a(x,y)|\,\dmu(x)<\infty.$$ 
Since $(x'',y'')_\alpha=(y'',x'')_\alpha$, we have $T^yh(x)=T^x\check h(y)$ with $\check h(z',z'')=h(-z',z'')$, 
so the same bound holds with the roles of $x$ and $y$ interchanged. 
By Schur's test, $T^{\delta,N_\ast}$ is bounded on $L^2_\gamma$, with a bound that may depend on $\delta$ and $N_\ast$.

\emph{Fiber identity.} Let $f\in L^2_\gamma$ have compact support. For fixed $x',y'\in\R^m$ put
\[
k_{x'-y'}(s)=K^{\delta,N_\ast}(x'-y',s),\qquad s\in[0,\infty)^N .
\]
This function lies in $L^1(\mu_N)\cap L^\infty$. Since $T^y$ acts as an ordinary translation in $x'$ and as the generalized translation in $x''$,
\[
T^{\delta,N_\ast}f(x)=\int_{\R^m}\prod_im_{x',y'}a_i\,\big(k_{x'-y'}\otimes''f(y',\cdot)\big)(x'')\,dy',
\]
where $\otimes''$ is the $B$-convolution in the Bessel variables. The integrand is absolutely integrable in $(y',y'')$, so Fubini and \ref{F2} give, for almost every $\xi''\in(0,\infty)^N$,
\begin{align}\label{eq:fiberid}
&\Hn\big(T^{\delta,N_\ast}f\big)(x',\xi'')=T^{\delta,N_\ast}_{\xi''}\big[\Hn f(\cdot,\xi'')\big](x'),\notag\\
&T^{\delta,N_\ast}_{\xi''}g(x')=\int_{\R^m}K^{\delta,N_\ast}_{\xi''}(x'-y')\prod_im_{x',y'}a_i\,g(y')\,dy'.
\end{align}

\emph{Uniform bounds.} The kernel of $T^{\delta,N_\ast}_{\xi''}$ is bounded and integrable. Hence $T^{\delta,N_\ast}_{\xi''}$ coincides with the Christ--Journ\'e operator on $\R^m$ with kernel $K^{\delta,N_\ast}_{\xi''}$, given by an absolutely convergent integral. By Lemma~\ref{lem:trunc}, $K^{\delta,N_\ast}$ satisfies \eqref{K1}--\eqref{K3} with constant $CA$. By Lemma~\ref{lem:fibers}, $K^{\delta,N_\ast}_{\xi''}$ satisfies the Christ--Journ\'e conditions on $\R^m$ with constant $CA$, uniformly in $\delta$, $N_\ast$ and $\xi''$. By \cite[Theorem 1.1]{SeegerSmartStreet19}, which applies for every $m\ge1$ (for $m=1$ these are the Calder\'on commutators),
\[
\sup_{\delta,N_\ast,\xi''}\norm{T^{\delta,N_\ast}_{\xi''}}_{L^2(\R^m)\to L^2(\R^m)}\le CA\prod_i\norm{a_i}_\infty .
\]
By \eqref{eq:fiberid}, \ref{F1} and Fubini,
\begin{align*}
\norm{T^{\delta,N_\ast}f}_{L^2_\gamma}^2&=c\int_{(0,\infty)^N}\norm{T^{\delta,N_\ast}_{\xi''}\Hn f(\cdot,\xi'')}_{L^2(\R^m)}^2\,d\mu_N(\xi'')\\
&\le\Big(CA\prod_i\norm{a_i}_\infty\Big)^2\norm f_{L^2_\gamma}^2 .	
\end{align*}
By density, the same bound holds for all $f\in L^2_\gamma$.

\emph{Limit.} Bounded sets of operators on the separable Hilbert space $L^2_\gamma$ are sequentially compact in the weak operator topology. Hence there are $\delta_k\to0$ and $N_{\ast,k}\to\infty$ such that $T^{\delta_k,N_{\ast,k}}\to T$ weakly, and $T$ satisfies the same bound. Let $f,g\in L^2_\gamma$ have supports in $B(0,N_0)$ with $\operatorname{dist}(\operatorname{supp}f,\operatorname{supp}g)>2\delta_0$. For $x\in\operatorname{supp}g$, $y\in\operatorname{supp}f$ and every $\alpha$, \eqref{eq:rho} gives
\[
2\delta_0<|x-y|\le\big|\big(x'-y',(x'',y'')_\alpha\big)\big|\le|x|+|y|\le2N_0 .
\]
Hence $K^{\delta,N_\ast}=K$ at all relevant points once $\delta<\delta_0$ and $N_\ast>2N_0$, and 
$$\langle T^{\delta_k,N_{\ast,k}}f,g\rangle=\iint\mathcal K_af\bar g\,\dmu\,\dmu$$ 
for large $k$. Letting $k\to\infty$ shows that $T$ is associated with $\mathcal K_a$.
\end{proof}

\section{The dyadic pieces}\label{sec:pieces}

Let $\phi_j=\phi(2^{-j}\cdot)-\phi(2^{-j+1}\cdot)$ and $K_j=\phi_jK$.

\begin{lemma}\label{lem:pieces}
Let $R=2^j$. Then:
\begin{enumerate}[label=(P\arabic*)]
\item\label{P1} if $T^yK_j(x)\ne0$, then $|x-y|\le\frac65R$;
\item\label{P2} $|T^yK_j(x)|\lesssim A\,\mu_\gamma(B(y,R))^{-1}\mathbf 1_{\{|x-y|\le\frac65R\}}$;
\item\label{P3} $\int|T^yK_j(x)|\,\dmu(x)\lesssim A$;
\item\label{P4} for $|y-y_0|\le R/8$, $\displaystyle\int|T^yK_j(x)-T^{y_0}K_j(x)|\,\dmu(x)\lesssim A(|y-y_0|/R)^\varepsilon$.
\end{enumerate}
Moreover $\sum_j|T^yK_j(x)|\lesssim A|x-y|^{-Q_\gamma}$.
\end{lemma}

\begin{proof}
\ref{P1} follows from \eqref{eq:rho}.

\ref{P2}: We have $|K_j|\lesssim AR^{-Q_\gamma}\mathbf 1_{\{|z|\le2R\}}$, so
\[
|T^yK_j(x)|\lesssim AR^{-Q_\gamma}\prod_{i=1}^N\nu_{\gamma_i}\{\alpha_i:(x_i'',y_i'')_{\alpha_i}\le2R\}.
\]
Fix $i$. If $y_i''\le4R$, bound the $i$th factor by $1$. If $y_i''>4R$, then $x_i''\ge\frac7{10}y_i''$, because $|x-y|\le\frac65R$. Since $1-\cos\alpha\ge2\alpha^2/\pi^2$, the condition $(x_i'',y_i'')_{\alpha_i}\le2R$ forces $\alpha_i\le4R/y_i''$. Hence the $i$th factor is $\lesssim(R/y_i'')^{\gamma_i}$. Therefore
\[
|T^yK_j(x)|\lesssim AR^{-n}\prod_i(y_i''+R)^{-\gamma_i}\simeq A\,\mu_\gamma(B(y,R))^{-1}
\]
by Lemma~\ref{lem:ball}.

\ref{P3} follows from \ref{F3}.

\ref{P4}: Let $z=(x'-y',(x'',y'')_\alpha)$ and $z_0=(x'-y_0',(x'',y_0'')_\alpha)$. Then $|z-z_0|\le|y-y_0|=:\eta$, and both have nonnegative Bessel coordinates. As in \cite[(3.2)]{Lai26},
\[
|K_j(z)-K_j(z_0)|\lesssim AR^{-Q_\gamma}(\eta/R)^\varepsilon\mathbf 1_{\{|z_0|\le3R\}}.
\]
Integrate in $\alpha$ and $x$, and use \ref{F3} with $h=\mathbf 1_{B(0,3R)}$ and $\mu_\gamma(B(0,3R))\simeq R^{Q_\gamma}$.

The last assertion follows from $\sum_j|\phi_j|\le2$, \eqref{K1} and \eqref{eq:rho}.
\end{proof}

\section{A mixed local estimate for segment averages}\label{sec:mixed}

Let $k$ denote a scale parameter (Lai's $n$). Fix a real radial $\psi\in C_c^\infty(\R^m)$ that equals $1$ on $\{|\xi'|\le1\}$ and vanishes on $\{|\xi'|\ge2\}$, and set $S_sG=\psi^\vee_s*G$ on $\R^m$. Put
\begin{equation}\label{eq:params}
h_k=(1+k)^{-24},\qquad t_k=(1+k)^{-3},\qquad\rho_k=(1+k)^{-3},
\end{equation}
and fix $k_0$ such that $h_k\le1/20$, $\sqrt n\,2^{-k}\le h_kt_k$ and $2^k\ge4\sqrt n$ for $k\ge k_0$.

\begin{lemma}[Mixed local estimate]\label{lem:mixed}
Let $I=I'\times I''$ with $I'\subset\R^m$ a cube and $I''\subset[0,\infty)^N$ a box. Let $\lambda>0$ and $F=a\mathbf 1_{I'}$ with $\norm a_{L^\infty(\R^m)}\le1$. Let $\mathcal B$ be a finite family of dyadic cubes contained in $I$ with pairwise disjoint interiors. For $Q\in\mathcal B$ let $b_Q$ be supported in $Q$ with $m_Q=\norm{b_Q}_{L^1_\gamma}\le C_0\lambda\mu_\gamma(Q)$, and put $m(\mathcal B)=\sum_Qm_Q$. For $k\ge k_0$ let $R_Q=2^{L(Q)+k}$, $s_Q=2^{-k/2}R_Q$ and $u_Q=F-S_{s_Q}F$. Then there is $\kappa=\kappa(m)>0$ such that
\begin{align}\label{eq:mixed}
\sum_{Q\in\mathcal B}\int_Q|b_Q(y)|\frac{1}{\mu_\gamma(B(y,R_Q))}&\int_{B(y,2R_Q)}|m_{x',y'}u_Q|^2\,\dmu(x)\,\dmu(y)\notag\\
&\lesssim\Big(t_k^2+\rho_k^{\,m}+h_k^{-\kappa}\rho_k^{-2}2^{-k}\Big)m(\mathcal B)+h_k^{1/2}\lambda\,\mu_\gamma(I).
\end{align}
\end{lemma}

Let $\beta$, the $h_k$-separated set $\Theta_k\subset S^{m-1}$, the cells $\Omega_\nu$, the symbols $g_\nu(\xi')=\beta(\nu\cdot\xi'/(h_k|\xi'|))$ and the multipliers $G_\nu$ be as in \cite[\S5]{Lai26}, now on $\R^m$. Then $\#\Theta_k\lesssim h_k^{-(m-1)}$.

\begin{lemma}\label{lem:pmult}
For $\theta\in\Omega_\nu$ and $s>0$, the function
\[
p_{\theta,\nu,s}(\xi')=\frac{(1-g_\nu(\xi'))(1-\psi(s\xi'))}{i\,\theta\cdot\xi'}
\]
is smooth and bounded, and $\norm{p^\vee_{\theta,\nu,s}}_{L^1(\R^m)}\le Ch_k^{-\kappa_0}s$ with $\kappa_0=2N_0+1$, where $N_0$ is the smallest integer greater than $m/2$.
\end{lemma}

\begin{proof}
\emph{Smoothness.} On the support of $1-g_\nu$ we have $|\nu\cdot\xi'|\ge3h_k|\xi'|$, and since $|\theta-\nu|\le h_k$,
\[
|\theta\cdot\xi'|\ge|\nu\cdot\xi'|-|\theta-\nu||\xi'|\ge2h_k|\xi'|.
\]
The factor $1-\psi(s\xi')$ vanishes near $\xi'=0$. Hence the numerator vanishes in a neighbourhood of the zero set of $\theta\cdot\xi'$, and the quotient, extended by $0$ there, is smooth and bounded.

\emph{Dyadic pieces.} Let $\chi\in C_c^\infty(\{\frac12\le|\eta|\le2\})$ satisfy $\sum_{\ell\in\mathbb Z}\chi(2^{-\ell}\eta)=1$ for $\eta\ne0$. For $L=2^\ell$ put
\[
P_L(\eta)=\chi(\eta)\,p_{\theta,\nu,s}(L\eta)=\chi(\eta)\,\frac{(1-g_\nu(\eta))(1-\psi(sL\eta))}{iL\,\theta\cdot\eta},
\]
where we used that $g_\nu$ is homogeneous of degree $0$. Then $P_L=0$ if $2sL\le1$, since $\psi(sL\eta)=1$ for $|\eta|\le2$ in that case.

\emph{Derivative bounds.} On $\{\frac12\le|\eta|\le2\}$, the chain rule and homogeneity give $|\partial^\beta g_\nu(\eta)|\lesssim_\beta h_k^{-|\beta|}$. On the support of $1-g_\nu$, where $|\theta\cdot\eta|\ge h_k$, we have $|\partial^\beta(\theta\cdot\eta)^{-1}|\lesssim_\beta h_k^{-1-|\beta|}$. For $|\beta|>0$, $\partial^\beta[\psi(sL\eta)]=(sL)^{|\beta|}(\partial^\beta\psi)(sL\eta)$ vanishes unless $\frac12\le sL\le4$, and is then bounded. By the Leibniz rule,
\[
\norm{\partial^\beta P_L}_\infty\lesssim_\beta L^{-1}h_k^{-1-|\beta|},\qquad|\beta|\le2N_0 .
\]

\emph{Summation.} Integration by parts gives 
$$(1+|z|^2)^{N_0}P_L^\vee(z)=(2\pi)^{-m}\int e^{iz\cdot\eta}(1-\Delta_\eta)^{N_0}P_L(\eta)\,d\eta.$$ 
Since $2N_0>m$,
\[
\norm{P_L^\vee}_{L^1}\lesssim h_k^{-(2N_0+1)}L^{-1}\int(1+|z|^2)^{-N_0}dz\lesssim h_k^{-\kappa_0}L^{-1}.
\]
The inverse Fourier transform of $\chi(\cdot/L)p_{\theta,\nu,s}$ is $L^mP_L^\vee(L\,\cdot)$, which has the same $L^1$ norm as $P_L^\vee$. Summing over $L=2^\ell>1/(2s)$,
\[
\norm{p^\vee_{\theta,\nu,s}}_{L^1}\lesssim h_k^{-\kappa_0}\sum_{2^\ell>1/(2s)}2^{-\ell}\lesssim h_k^{-\kappa_0}s .\qedhere
\]
\end{proof}

\begin{proof}[Proof of Lemma~\ref{lem:mixed}]
Fix $k\ge k_0$. Young's inequality gives $\norm{u_Q}_\infty\le C_\psi:=1+\norm{\psi^\vee}_1$. For $y\in Q$ and $x\in B(y,2R_Q)$ write $v'=x'-y'$. We split $B(y,2R_Q)$ into the short part
\[
H^{\rm s}_Q(y)=\{x\in B(y,2R_Q):|v'|<\rho_kR_Q\}
\]
and the long part $H^{\rm l}_Q(y)=B(y,2R_Q)\setminus H^{\rm s}_Q(y)$.

\emph{Step 1: short segments.} We have $|m_{x',y'}u_Q|\le C_\psi$. Moreover
\[
H^{\rm s}_Q(y)\subset\{|x'-y'|<\rho_kR_Q\}\times\{x''\in[0,\infty)^N:|x''-y''|\le2R_Q\}.
\]
Hence, by Lemma~\ref{lem:ball},
\begin{align*}
\int_{H^{\rm s}_Q(y)}|m_{x',y'}u_Q|^2\dmu(x)&\le C_\psi^2(\rho_kR_Q)^m\prod_{i=1}^N\int_{|x_i''-y_i''|\le2R_Q}(x_i'')^{\gamma_i}dx_i''\\
&\lesssim\rho_k^{\,m}R_Q^{\,n}\prod_i(y_i''+R_Q)^{\gamma_i}\simeq\rho_k^{\,m}\mu_\gamma(B(y,R_Q)).	
\end{align*}
Integrating against $|b_Q(y)|\,\dmu(y)$ and summing, the short part contributes $\lesssim\rho_k^{\,m}m(\mathcal B)$ to \eqref{eq:mixed}.

\emph{Step 2: decomposition on long segments.} For $x\in H^{\rm l}_Q(y)$ let $\theta=v'/|v'|$, and let $\nu\in\Theta_k$ be such that $\theta\in\Omega_\nu$. Write $m_{x',y'}u_Q=A_1+A_2+A_3$, where
\begin{align*}
&A_1=\int_0^{t_k}u_Q(y'+tv')\,dt,\\
&A_2=\int_{t_k}^1(\mathrm{Id}-G_\nu)u_Q(y'+tv')\,dt,\\
&A_3=\int_{t_k}^1G_\nu u_Q(y'+tv')\,dt,	
\end{align*}
and use $|A_1+A_2+A_3|^2\le3\sum_i|A_i|^2$.

\emph{Step 3: $A_1$.} We have $|A_1|\le C_\psi t_k$. Since $\mu_\gamma(B(y,2R_Q))\lesssim\mu_\gamma(B(y,R_Q))$, the contribution is $\lesssim t_k^2m(\mathcal B)$.

\emph{Step 4: $A_2$.} Fix a displacement $v'\in\R^m$ with $\rho_kR_Q\le|v'|\le2R_Q$. Then $\theta$ and $\nu$ are fixed as $y'$ varies. Put $s=s_Q$ and $V=p^\vee_{\theta,\nu,s}*F$. By Lemma~\ref{lem:pmult},
\[
\norm V_\infty\le\norm{p^\vee_{\theta,\nu,s}}_1\norm F_\infty\lesssim h_k^{-\kappa_0}s_Q .
\]
Let $A_2(y',v')$ denote the defining integral, extended to all $y'\in\R^m$. Since $F\in L^2(\R^m)$ and translations are continuous in $L^2$, the Fourier transform in $y'$ commutes with the $t$-integral. As $u_Q$ has symbol $(1-\psi(s\xi'))\hat F$,
\begin{align*}
\mathcal F_{y'}[A_2(\cdot,v')](\xi')&=(1-g_\nu(\xi'))(1-\psi(s\xi'))\hat F(\xi')\int_{t_k}^1e^{itv'\cdot\xi'}dt\\
&=\frac{e^{iv'\cdot\xi'}-e^{it_kv'\cdot\xi'}}{|v'|}\,\hat V(\xi').	
\end{align*}
Here we used that $iv'\cdot\xi'=i|v'|\,\theta\cdot\xi'\ne0$ on the support of the multiplier. Inverting, for almost every $y'$,
\begin{align*}
&A_2(y',v')=\frac{V(y'+v')-V(y'+t_kv')}{|v'|},\\
&|A_2(y',v')|\le\frac{2\norm V_\infty}{\rho_kR_Q}\lesssim h_k^{-\kappa_0}\rho_k^{-1}2^{-k/2}.	
\end{align*}
The bound is uniform in $v'$. The cells $\Omega_\nu$ form a finite measurable partition, so $A_2$ is jointly measurable in $(y',v')$. By Fubini and the change of variables $x'=y'+v'$, the bound holds for almost every $(x,y)$ with $x\in H^{\rm l}_Q(y)$. The contribution is $\lesssim h_k^{-2\kappa_0}\rho_k^{-2}2^{-k}m(\mathcal B)$.

\emph{Step 5: $A_3$, reduction to $\R^m$.} If $m=1$, then $\Theta_k=\{\pm1\}$ and $|\nu\xi'|=|\xi'|>5h_k|\xi'|$ for $\xi'\ne0$. Hence $g_\nu\equiv0$ and $A_3=0$. Let now $m\ge2$, and let $M$ be the centered Hardy--Littlewood maximal operator on $\R^m$. Since $|\psi_s^\vee(z')|\lesssim s^{-m}(1+|z'|/s)^{-m-1}$, there is $C_*$ with $|S_sw|\le C_*Mw$ for all $s>0$. As $G_\nu$ commutes with $S_s$, the function
\[
U_\nu=|G_\nu F|+C_*M(G_\nu F)
\]
dominates $|G_\nu u_Q|$ for every $Q$. By Cauchy--Schwarz in $t$,
\[
|A_3|^2\le\int_{t_k}^1U_\nu\big(y'+t(x'-y')\big)^2dt .
\]
Fix $t\in[t_k,1]$. The integrand does not depend on $x''$. For fixed $x'$, the $x''$-section of $B(y,2R_Q)$ lies in $\{x''\in[0,\infty)^N:|x''-y''|\le2R_Q\}$, whose $\mu_N$-measure is $\lesssim R_Q^N\prod_i(y_i''+R_Q)^{\gamma_i}$. By Lemma~\ref{lem:ball},
\begin{equation}\label{eq:A3red}
\frac{1}{\mu_\gamma(B(y,R_Q))}\int_{\substack{x\in H^{\rm l}_Q(y)\\ \theta\in\Omega_\nu}}U_\nu(y'+tv')^2\dmu(x)\lesssim R_Q^{-m}\int_{\substack{|v'|\le2R_Q\\ v'/|v'|\in\Omega_\nu}}U_\nu(y'+tv')^2dv' .
\end{equation}
Choose an orthonormal frame $e_1=\nu,e_2,\dots,e_m$ and put
\[
B_\nu=\big\{z':|z'\cdot\nu|\le\tfrac12,\ |z'\cdot e_i|\le\tfrac{h_k}2\ (2\le i\le m)\big\},\qquad J_{Q,\nu,t}=y_Q'+10tR_QB_\nu,
\]
so that $|J_{Q,\nu,t}|=(10tR_Q)^mh_k^{m-1}$. For $y\in Q$, the half diagonal of $Q$ and the choice of $k_0$ give $|y'-y_Q'|\le\frac{\sqrt n}22^{-k}R_Q\le\frac12h_ktR_Q$. In particular $Q'\subset J_{Q,\nu,t}$. For $z'=y'+tv'$ with $|v'|\le2R_Q$ and $\theta\in\Omega_\nu$, we have $z'-y'_Q=(y'-y'_Q)+t|v'|\theta$, and since $e_i\perp\nu$ for $i\ge2$,
\begin{align*}
&|(z'-y_Q')\cdot\nu|\le\tfrac12h_ktR_Q+2tR_Q<5tR_Q,\\
&|(z'-y_Q')\cdot e_i|\le\tfrac12h_ktR_Q+2tR_Q|\theta-\nu|\le\tfrac52h_ktR_Q .	
\end{align*}
Hence $z'\in J_{Q,\nu,t}$. The change of variables $z'=y'+tv'$ has Jacobian $t^m$, so the right-hand side of \eqref{eq:A3red} is at most
\[
R_Q^{-m}t^{-m}\int_{J_{Q,\nu,t}}U_\nu^2\,dz'=\frac{10^mh_k^{m-1}}{|J_{Q,\nu,t}|}\int_{J_{Q,\nu,t}}U_\nu^2\,dz' .
\]
Integrating against $|b_Q(y)|\,\dmu(y)$ supplies the factor $m_Q$. After summing over $Q$ and $\nu$, it remains to bound
\begin{equation}\label{eq:weightsum}
\int_{t_k}^1\int_{\R^m}\sum_{\nu\in\Theta_k}W_{\nu,t}U_\nu^2\,dz'\,dt,\qquad W_{\nu,t}=h_k^{m-1}\sum_{Q\in\mathcal B}\frac{m_Q}{|J_{Q,\nu,t}|}\mathbf 1_{J_{Q,\nu,t}} .
\end{equation}

\emph{Step 6: bounds for the weights.} Let $2<q<\infty$ and $q'=q/(q-1)$. Let $M_\nu$ be the maximal operator over the sets $a+rB_\nu$, $a\in\R^m$, $r>0$, containing the point. If $L_\nu$ maps the standard basis to $\nu,h_ke_2,\dots,h_ke_m$, then $(M_\nu w)\circ L_\nu=M_{\rm cube}(w\circ L_\nu)$, where $M_{\rm cube}$ is the uncentered cube maximal operator. Since $\norm{w\circ L_\nu}_{q'}=|\det L_\nu|^{-1/q'}\norm w_{q'}$, we obtain $\norm{M_\nu w}_{q'}\le C_{m,q}\norm w_{q'}$, uniformly in $\nu$ and $h_k$. For $z'\in Q'\subset J_{Q,\nu,t}$, the average of $|w|$ over $J_{Q,\nu,t}$ is at most $M_\nu w(z')$. Using $m_Q\le C_0\lambda\mu_\gamma(Q)=C_0\lambda|Q'|\mu_N(Q'')$,
\begin{align*}
\int W_{\nu,t}|w|\,dz'&=h_k^{m-1}\sum_Q\frac{m_Q}{|J_{Q,\nu,t}|}\int_{J_{Q,\nu,t}}|w|\le h_k^{m-1}\sum_Q\frac{m_Q}{|Q'|}\int_{Q'}M_\nu w\\
&\le C_0h_k^{m-1}\lambda\int_{\R^m}M_\nu w(z')\sum_Q\mu_N(Q'')\mathbf 1_{Q'}(z')\,dz'.	
\end{align*}
We claim that $\sum_Q\mu_N(Q'')\mathbf 1_{Q'}\le\mu_N(I'')\mathbf 1_{I'}$. Let $Q_1\ne Q_2$ in $\mathcal B$ with $z'\in Q_1'\cap Q_2'$. The dyadic cubes $Q_1'$ and $Q_2'$ are nested, so their interiors intersect. If the interiors of $Q_1''$ and $Q_2''$ also intersected, then so would those of $Q_1$ and $Q_2$. Hence the boxes $Q''$ with $z'\in Q'$ have pairwise disjoint interiors, and they lie in $I''$. Therefore, by H\"older's inequality on $I'$,
\[
\int W_{\nu,t}|w|\le C_0h_k^{m-1}\lambda\,\mu_N(I'')\,|I'|^{1/q}\norm{M_\nu w}_{q'}\lesssim h_k^{m-1}\lambda\,\mu_N(I'')|I'|^{1/q}\norm w_{q'} .
\]
By duality, $\norm{W_{\nu,t}}_q\lesssim h_k^{m-1}\lambda\mu_N(I'')|I'|^{1/q}$, and since $\#\Theta_k\lesssim h_k^{-(m-1)}$,
\begin{equation}\label{eq:maxW}
\Big\|\max_\nu W_{\nu,t}\Big\|_q\le\Big(\sum_\nu\norm{W_{\nu,t}}_q^q\Big)^{1/q}\lesssim h_k^{(m-1)(1-1/q)}\lambda\,\mu_N(I'')|I'|^{1/q}.
\end{equation}

\emph{Step 7: summation in the directions.} Fix $\xi'\ne0$ and $\omega=\xi'/|\xi'|$. If $g_\nu(\xi')\ne0$, then $|\nu\cdot\omega|\le5h_k$, and the cap of radius $h_k/3$ about $\nu$ lies in the strip $\{\theta\in S^{m-1}:|\theta\cdot\omega|\le6h_k\}$. Writing $\theta=r\omega+\sqrt{1-r^2}\,\eta$ with $\eta\in S^{m-2}\cap\omega^\perp$, the strip has measure
\[
|S^{m-2}|\int_{-6h_k}^{6h_k}(1-r^2)^{(m-3)/2}dr\lesssim h_k .
\]
The caps of radius $h_k/3$ are disjoint and have measure $\simeq h_k^{m-1}$. Since $|g_\nu|\le1$, it follows that $\sum_\nu|g_\nu(\xi')|^2\lesssim h_k^{-(m-2)}$. Put $\Psi=(\sum_\nu U_\nu^2)^{1/2}$. By the $L^2$ boundedness of $M$, Plancherel's theorem, and $\norm F_2^2\le|I'|$,
\[
\norm\Psi_2^2\lesssim\sum_\nu\norm{G_\nu F}_2^2=(2\pi)^{-m}\int\sum_\nu|g_\nu|^2|\hat F|^2\lesssim h_k^{-(m-2)}|I'| .
\]
Since $|\xi'|^{|\beta|}|\partial^\beta g_\nu(\xi')|\lesssim h_k^{-|\beta|}$ for $|\beta|\le m+2$, the Mihlin multiplier theorem and the $L^4$ boundedness of $M$ give $\norm{U_\nu}_4\lesssim h_k^{-(m+2)}\norm F_4$. Since $\norm F_4^2\le|I'|^{1/2}$,
\[
\norm\Psi_4^2=\Big\|\sum_\nu U_\nu^2\Big\|_2\le\sum_\nu\norm{U_\nu}_4^2\lesssim h_k^{-2\kappa_1}|I'|^{1/2},\qquad\kappa_1=m+2+\tfrac{m-1}2 .
\]
Since $1<q'<2$, interpolation at $2q'$ with $\alpha=2/q$, so that $\frac1{2q'}=\frac{1-\alpha}2+\frac\alpha4$, gives
\[
\norm{\Psi^2}_{q'}=\norm\Psi_{2q'}^2\le\norm\Psi_2^{2(1-\alpha)}\norm\Psi_4^{2\alpha}\lesssim h_k^{-(m-2)(1-2/q)-4\kappa_1/q}|I'|^{1/q'}.
\]
By H\"older's inequality and \eqref{eq:maxW}, uniformly in $t\in[t_k,1]$,
\begin{align*}
\int\sum_\nu W_{\nu,t}U_\nu^2\,dz'&\le\Big\|\max_\nu W_{\nu,t}\Big\|_q\norm{\Psi^2}_{q'}\\
&\lesssim h_k^{1-(5m+9)/q}\lambda\,\mu_N(I'')|I'|=h_k^{1-(5m+9)/q}\lambda\,\mu_\gamma(I).	
\end{align*}
Indeed, the exponent equals $(m-1)(1-\frac1q)-(m-2)(1-\frac2q)-\frac{4\kappa_1}q=1-\frac{5m+9}q$. Choosing $q=2(5m+9)$ and integrating in $t$ bounds \eqref{eq:weightsum} by $\lesssim h_k^{1/2}\lambda\mu_\gamma(I)$.

Steps 1--7 prove \eqref{eq:mixed} with $\kappa=2\kappa_0$.
\end{proof}

\section{Weak type \texorpdfstring{$(1,1)$}{(1,1)}}\label{sec:weak}

\begin{theorem}\label{thm:weak}
Let $m\ge1$, $\gamma\in(0,\infty)^N$, let $K$ satisfy \eqref{K1}--\eqref{K3}, and let $a_1,\dots,a_l\in L^\infty(\R^m)$. Let $T$ be an operator associated with $\mathcal K_a$ such that $\norm T_{L^2_\gamma\to L^2_\gamma}\le C_1A\prod_i\norm{a_i}_\infty$, for instance the operator of Theorem~\ref{thm:L2}. Then $T$ extends from $L^1_\gamma\cap L^2_\gamma$ to a map of weak type $(1,1)$:
\[
\lambda\,\mu_\gamma\big(\{x:|Tf(x)|>\lambda\}\big)\le CA\prod_i\norm{a_i}_\infty\norm f_{L^1_\gamma},\qquad\lambda>0 .
\]
\end{theorem}

By homogeneity we assume $A\le1$ and $\norm{a_i}_\infty\le1$. Let $T_j$ be the operator with kernel $\mathcal K_{a,j}(x,y)=\prod_im_{x',y'}a_i\cdot T^yK_j(x)$, the dyadic pieces of \eqref{eq:factor}.

\subsection{Calder\'on--Zygmund decomposition}
Let $\mathcal D$ be the dyadic cubes of $\R^n$ contained in $\cD$. A cube $Q\in\mathcal D$ has side length $2^{L(Q)}$, center $y_Q$, and $Q=Q'\times Q''$. By Lemma~\ref{lem:ball}, $\mu_\gamma(\hat Q)\le C_D\mu_\gamma(Q)$ for the parent $\hat Q$. We first prove the estimate for compactly supported dyadic step functions $f$; these are dense in $L^1_\gamma$ and approximate $f\in L^1_\gamma\cap L^2_\gamma$ in both norms, and the general case follows by the usual density argument \cite[\S2.4]{Lai26}.

Fix $\lambda>0$. Let $\mathcal Q$ be the maximal $Q\in\mathcal D$ with $\mu_\gamma(Q)^{-1}\int_Q|f|\,\dmu>\lambda$. This is a finite family of cubes with disjoint interiors, because $f$ is a compactly supported step function. Put
\[
b_Q=\Big(f-\frac{1}{\mu_\gamma(Q)}\int_Qf\,\dmu\Big)\mathbf 1_Q,\qquad g=f-\sum_{Q\in\mathcal Q}b_Q .
\]
By maximality and doubling,
\begin{gather*}
\sum_Q\mu_\gamma(Q)\le\lambda^{-1}\norm f_{L^1_\gamma},\qquad\norm g_{L^1_\gamma}\le\norm f_{L^1_\gamma},\qquad\norm g_\infty\le C_D\lambda,\\
\operatorname{supp}b_Q\subset Q,\qquad\int b_Q\,\dmu=0,\qquad m_Q:=\norm{b_Q}_{L^1_\gamma}\le C_0\lambda\mu_\gamma(Q),\qquad\sum_Qm_Q\le2\norm f_{L^1_\gamma},
\end{gather*}
with $C_0=2C_D$.

\emph{Good part.} By Chebyshev's inequality and the $L^2$ bound,
\[
\mu_\gamma(\{|Tg|>\lambda/2\})\le4\lambda^{-2}\norm{Tg}_{L^2_\gamma}^2\lesssim\lambda^{-2}\norm g_\infty\norm g_{L^1_\gamma}\lesssim\lambda^{-1}\norm f_{L^1_\gamma}.
\]

\emph{Exceptional set.} Let $E=\bigcup_Q2^{10}Q$. By doubling, $\mu_\gamma(E)\lesssim\sum_Q\mu_\gamma(Q)\le\lambda^{-1}\norm f_{L^1_\gamma}$. If $x\notin E$ and $y\in Q$, then $|x-y|\ge\frac12(2^{10}-1)2^{L(Q)}>\frac652^{L(Q)-1}$. By \ref{P1}, $T^yK_j(x)=0$ for $j<L(Q)$. We write $j(Q,k)=L(Q)+k$ and $R_Q=2^{j(Q,k)}$ for $k\ge0$. For a finite $\mathcal F\subset\mathcal Q$ put $M_{\mathcal F}=\sum_{Q\in\mathcal F}m_Q$.

\subsection{Small \texorpdfstring{$k$}{k}}
Since $|m_{x',y'}a_i|\le1$, Fubini and \ref{P3} give
\[
\norm{T_jb_Q}_{L^1_\gamma}\le\int|b_Q(y)|\int|T^yK_j(x)|\,\dmu(x)\,\dmu(y)\lesssim m_Q .
\]
Hence $\sum_{0\le k<k_0}\sum_{Q\in\mathcal F}\norm{T_{j(Q,k)}b_Q}_{L^1_\gamma}\lesssim k_0M_{\mathcal F}$.

\subsection{Sparse cubes}
Fix $k\ge k_0$. Let $D_Q=16\cdot2^kQ$ be the closed concentric dilate in $\R^n$, of side length $d_Q=16R_Q$, and let $D_Q^+=D_Q\cap\cD$. If $y\in Q$ and $|x-y|\le2R_Q$, then $|x-y_Q|_\infty\le2R_Q+\frac12\ell(Q)<8R_Q$, so $x,y\in D_Q^+$. Moreover $B(y,R_Q)\subset D_Q^+\subset B(y,16\sqrt nR_Q)$ for $y\in Q$, so $\mu_\gamma(D_Q^+)\simeq\mu_\gamma(B(y,R_Q))$ by doubling. Hence \ref{P1}--\ref{P2} give
\begin{equation}\label{eq:ptw}
|T_{j(Q,k)}b_Q(x)|\le\int_Q|b_Q(y)||T^yK_j(x)|\,\dmu(y)\lesssim\frac{m_Q}{\mu_\gamma(D_Q^+)}\mathbf 1_{D_Q^+}(x).
\end{equation}
Let $\delta_k=(1+k)^{-4}$. Call $Q\in\mathcal F$ \emph{sparse} if
\begin{equation}\label{eq:sparse}
\sum_{\substack{P\in\mathcal F:\ L(P)\le L(Q)\\D_P\cap D_Q\ne\emptyset}}m_P\le\delta_k\lambda\,\mu_\gamma(D_Q^+),
\end{equation}
and \emph{dense} otherwise. The sum includes $Q$ itself. (If $D_P\cap D_Q\ne\emptyset$, then this box contains points of $\cD$, since both cubes are centered in $\cD$.) Put $H=\sum_{Q\ \rm sparse}m_Q\mu_\gamma(D_Q^+)^{-1}\mathbf 1_{D_Q^+}$. Then
\begin{align*}
\norm H_{L^2_\gamma}^2&=\sum_{P,Q\ \rm sparse}\frac{m_Pm_Q\,\mu_\gamma(D_P^+\cap D_Q^+)}{\mu_\gamma(D_P^+)\mu_\gamma(D_Q^+)}\\
&\le2\sum_{Q\ \rm sparse}\frac{m_Q}{\mu_\gamma(D_Q^+)}\sum_{\substack{L(P)\le L(Q)\\D_P\cap D_Q\ne\emptyset}}m_P
\le2\delta_k\lambda M_{\mathcal F}.	
\end{align*}
Here we used symmetry, $\mu_\gamma(D_P^+\cap D_Q^+)\le\mu_\gamma(D_P^+)$, and \eqref{eq:sparse}. By \eqref{eq:ptw},
\begin{equation}\label{eq:sparsebound}
\Big\|\sum_{Q\ \rm sparse}T_{j(Q,k)}b_Q\Big\|_{L^2_\gamma}\lesssim(1+k)^{-2}(\lambda M_{\mathcal F})^{1/2}.
\end{equation}

\subsection{Covering of the dense cubes}
List the dense cubes in nonincreasing order of $d_Q$. Repeat the following until all cubes are assigned: choose the first unassigned cube $S$, and assign to $S$ every unassigned $Q$ with $3D_Q\cap3D_S\ne\emptyset$, including $S$ itself. Let $\mathcal S$ be the set of representatives and $\mathcal Q(S)$ the cubes assigned to $S$. This gives a partition of the dense cubes. Two retained dilates $3D_S$, $3D_{S'}$ cannot intersect, since the step for the earlier one would have assigned the later one.

\emph{Containment.} Let $Q\in\mathcal Q(S)$. Then $d_Q\le d_S$, and there is $w\in3D_Q\cap3D_S$. Hence $|y_Q-y_S|_\infty\le\frac32(d_Q+d_S)$. For $z\in3D_Q$,
\[
|z-y_S|_\infty\le\tfrac32d_Q+\tfrac32(d_Q+d_S)\le\tfrac92d_S,
\]
so $Q\subset D_Q\subset3D_Q\subset I_S:=9D_S$. Put $I_S^+=I_S\cap\cD=I_S'\times I_S''$, a box with $I_S'$ a cube.

\emph{Volume.} Let $\mu_b(U)=\sum_{P\in\mathcal F}\int_{U\cap P}|b_P|\,\dmu$. If $P$ is counted in the density test at $S$, then $d_P\le d_S$ and $D_P\cap D_S\ne\emptyset$, which gives $|y_P-y_S|_\infty\le\frac12(d_P+d_S)$ and hence $P\subset D_P\subset3D_S$. Since $S$ is dense,
\[
\mu_b(3D_S)\ge\sum_{\substack{d_P\le d_S\\D_P\cap D_S\ne\emptyset}}m_P>\delta_k\lambda\,\mu_\gamma(D_S^+).
\]
The sets $3D_S$ are pairwise disjoint, and $\mu_\gamma(I_S^+)\lesssim\mu_\gamma(D_S^+)$ by doubling. Hence
\begin{equation}\label{eq:cover}
\sum_{S\in\mathcal S}\mu_\gamma(I_S^+)\lesssim\frac{1}{\delta_k\lambda}\sum_S\mu_b(3D_S)\le\frac{M_{\mathcal F}}{\delta_k\lambda},\qquad\sum_{S\in\mathcal S}\sum_{Q\in\mathcal Q(S)}m_Q\le M_{\mathcal F}.
\end{equation}

\emph{Localization.} If $Q\in\mathcal Q(S)$, $y\in Q$ and $|x-y|\le2R_Q$, then $x,y\in D_Q^+\subset I_S^+$. Hence $x',y'\in I_S'$, and by convexity of $I_S'$,
\begin{equation}\label{eq:localize}
m_{x',y'}a_i=m_{x',y'}(a_i\mathbf 1_{I_S'}),\qquad1\le i\le l .
\end{equation}

\subsection{Dense cubes}
\emph{Smoothing.} For $Q\in\mathcal Q(S)$ put
\[
F_{i,S}=a_i\mathbf 1_{I_S'},\qquad s_Q=2^{-k/2}R_Q,\qquad a_{i,Q}=S_{s_Q}F_{i,S},\qquad u_{i,Q}=F_{i,S}-a_{i,Q},
\]
and let $T^{\rm sm}_jb_Q$ be defined like $T_jb_Q$ with $a_i$ replaced by $a_{i,Q}$. Define the measure
\[
d\rho_Q(x,y)=|b_Q(y)|\mathbf 1_Q(y)\,\mu_\gamma(B(y,R_Q))^{-1}\mathbf 1_{B(y,2R_Q)}(x)\,\dmu(x)\,\dmu(y).
\]
By doubling, $\int d\rho_Q\lesssim m_Q$. Lemma~\ref{lem:mixed}, applied to $\mathcal B=\mathcal Q(S)$, $I=I_S^+$ and $F=F_{i,S}$, gives
\[
\sum_{Q\in\mathcal Q(S)}\int|m_{x',y'}u_{i,Q}|^2\,d\rho_Q\lesssim\Big(t_k^2+\rho_k^{\,m}+h_k^{-\kappa}\rho_k^{-2}2^{-k}\Big)\sum_{Q\in\mathcal Q(S)}m_Q+h_k^{1/2}\lambda\,\mu_\gamma(I_S^+).
\]
Summing over $S$ and using \eqref{eq:cover},
\begin{equation}\label{eq:Ei}
\mathcal E_i:=\sum_S\sum_{Q\in\mathcal Q(S)}\int|m_{x',y'}u_{i,Q}|^2\,d\rho_Q\lesssim e_k^2M_{\mathcal F},\qquad e_k^2=t_k^2+\rho_k^{\,m}+h_k^{-\kappa}\rho_k^{-2}2^{-k}+h_k^{1/2}\delta_k^{-1}.
\end{equation}
For $(x,y)$ in the support of $\rho_Q$, \eqref{eq:localize} and the telescoping identity give
\[
\prod_im_{x',y'}F_{i,S}-\prod_im_{x',y'}a_{i,Q}=\sum_{i=1}^l\Big(\prod_{k<i}m_{x',y'}a_{k,Q}\Big)\big(m_{x',y'}u_{i,Q}\big)\Big(\prod_{k>i}m_{x',y'}F_{k,S}\Big).
\]
The factors other than $m_{x',y'}u_{i,Q}$ are bounded by $\max(1,\norm{\psi^\vee}_1)$. Since 
$$|T^yK_j(x)|\lesssim\mu_\gamma(B(y,R_Q))^{-1}\mathbf 1_{B(y,2R_Q)}(x)$$ 
by \ref{P1}--\ref{P2}, Cauchy--Schwarz with respect to $\rho_Q$ and then in the sum over $Q$ give
\begin{align*}
\sum_{Q\ \rm dense}\norm{T_{j(Q,k)}b_Q-T^{\rm sm}_{j(Q,k)}b_Q}_{L^1_\gamma}&\lesssim_l\sum_{i=1}^l\sum_Q\int|m_{x',y'}u_{i,Q}|\,d\rho_Q\\
&\lesssim_l\sum_{i=1}^l\Big(\sum_Q\int d\rho_Q\Big)^{1/2}\mathcal E_i^{1/2}\lesssim_le_kM_{\mathcal F}.	
\end{align*}
\emph{Endpoint replacement.} By Young's inequality, $\norm{a_{i,Q}}_\infty\le\norm{\psi^\vee}_1$ 
and $\norm{\nabla a_{i,Q}}_\infty\le s_Q^{-1}\norm{\nabla\psi^\vee}_1$. 
At parameter $t$, the points of the segments from $y'$ and from $y_Q'$ to $x'$ are $(1-t)|y'-y_Q'|$ apart. 
Since $|y'-y_Q'|\le\sqrt n\,2^{L(Q)}$ for $y\in Q$,
\begin{align*}
|m_{x',y'}a_{i,Q}-m_{x',y_Q'}a_{i,Q}|&\le\norm{\nabla a_{i,Q}}_\infty|y'-y'_Q|\int_0^1(1-t)\,dt\\
&\lesssim\frac{2^{L(Q)}}{s_Q}=2^{-k/2}.	
\end{align*}
Let $v_Q(x)=\prod_im_{x',y'_Q}a_{i,Q}$, which is independent of $y$. By the telescoping identity, $|\prod_im_{x',y'}a_{i,Q}-v_Q(x)|\lesssim_l2^{-k/2}$. 
Replacing the product by $v_Q(x)$ in $T^{\rm sm}_jb_Q$ produces $v_Q\,(K_j\otimes b_Q)$, where 
$$(K_j\otimes b_Q)(x)=\int T^yK_j(x)b_Q(y)\,\dmu(y).$$
By \ref{P3},
\begin{align*}
\norm{T^{\rm sm}_jb_Q-v_Q\,(K_j\otimes b_Q)}_{L^1_\gamma}&\lesssim_l2^{-k/2}\int|b_Q(y)|\int|T^yK_j(x)|\,\dmu(x)\,\dmu(y)\\
&\lesssim_l2^{-k/2}m_Q .	
\end{align*}
\emph{Cancellation.} Since $\int b_Q\,\dmu=0$,
\[
(K_j\otimes b_Q)(x)=\int_Q\big(T^yK_j(x)-T^{y_Q}K_j(x)\big)b_Q(y)\,\dmu(y).
\]
For $k\ge k_0$ and $y\in Q$ we have $|y-y_Q|\le\frac{\sqrt n}2\ell(Q)=\frac{\sqrt n}22^{-k}R_Q\le R_Q/8$. By \ref{P4} and $\norm{v_Q}_\infty\le\norm{\psi^\vee}_1^l$,
\[
\norm{v_Q(K_j\otimes b_Q)}_{L^1_\gamma}\lesssim_l\int_Q|b_Q(y)|\Big(\frac{|y-y_Q|}{R_Q}\Big)^\varepsilon\dmu(y)\lesssim_l2^{-k\varepsilon}m_Q .
\]

\emph{Summation.} Combining the three estimates with \eqref{eq:cover},
\[
\sum_{Q\ \rm dense}\norm{T_{j(Q,k)}b_Q}_{L^1_\gamma}\lesssim_l\gamma_kM_{\mathcal F},\qquad\gamma_k=e_k+2^{-k/2}+2^{-k\varepsilon}.
\]
By \eqref{eq:params} and $\delta_k=(1+k)^{-4}$,
\[
e_k\lesssim(1+k)^{-3}+(1+k)^{-3m/2}+(1+k)^{12\kappa+3}2^{-k/2}+(1+k)^{-4}.
\]
Since $m\ge1$, all four terms are summable, and so $\sum_{k\ge k_0}\gamma_k<\infty$.

\subsection{Completion}
Let
\[
X=\sum_{0\le k<k_0}\sum_{Q\in\mathcal F}T_{j(Q,k)}b_Q+\sum_{k\ge k_0}\sum_{Q\ \rm dense}T_{j(Q,k)}b_Q,\qquad Y=\sum_{k\ge k_0}\sum_{Q\ \rm sparse}T_{j(Q,k)}b_Q .
\]
The series defining $X$ converges absolutely in $L^1_\gamma$ with $\norm X_{L^1_\gamma}\lesssim_{l,\varepsilon}M_{\mathcal F}$. By \eqref{eq:sparsebound}, the series defining $Y$ converges in $L^2_\gamma$ with $\norm Y_{L^2_\gamma}\lesssim(\lambda M_{\mathcal F})^{1/2}$.

\emph{Identification.} Fix $x\notin E$ and $Q\in\mathcal F$. For $y\in Q$, Lemma~\ref{lem:pieces} gives $\sum_j|T^yK_j(x)|\lesssim|x-y|^{-Q_\gamma}\lesssim2^{-L(Q)Q_\gamma}$. Moreover $\sum_jT^yK_j(x)=T^yK(x)$ by dominated convergence in $\alpha$, since $\sum_j|K_j|\le2|K|$ and $|K(z)|\le|x-y|^{-Q_\gamma}$ for $z=(x'-y',(x'',y'')_\alpha)$ by \eqref{eq:rho}. Unlike the Euclidean case, infinitely many $j$ may contribute at a given $x$, because the dyadic pieces are supported in balls. The series still converges absolutely and uniformly in $y\in Q$. By Fubini and the vanishing for $j<L(Q)$,
\[
\sum_{k\ge0}T_{j(Q,k)}b_Q(x)=\int\mathcal K_a(x,y)b_Q(y)\,\dmu(y),\qquad x\notin E .
\]
Since $T$ is associated with $\mathcal K_a$, the right-hand side equals $Tb_Q(x)$ for almost every $x\notin E$. Since the partial sums of $X+Y$ converge in measure, $X+Y=T\big(\sum_{Q\in\mathcal F}b_Q\big)$ almost everywhere on $\cD\setminus E$.

\emph{Conclusion.} By Chebyshev's inequality and $\sum_Qm_Q\le2\norm f_{L^1_\gamma}$,
\begin{align*}
\mu_\gamma\Big(\Big\{x\notin E:\Big|T\Big(\sum_{Q\in\mathcal F}b_Q\Big)(x)\Big|>\frac\lambda2\Big\}\Big)&\le\frac4\lambda\norm X_{L^1_\gamma}+\frac{16}{\lambda^2}\norm Y_{L^2_\gamma}^2\\
&\lesssim\frac{M_{\mathcal F}}\lambda\lesssim\frac{\norm f_{L^1_\gamma}}\lambda .	
\end{align*}
The constant does not depend on $\mathcal F$. Taking $\mathcal F=\mathcal Q$ and combining with the bounds for $g$ and $E$ proves Theorem~\ref{thm:weak}. \qed

\section{\texorpdfstring{$L^p$}{Lp} bounds and commutators}\label{sec:Lp}

\begin{corollary}\label{cor:Lp}
Under the hypotheses of Theorem~\ref{thm:weak}, $T$ is bounded on $L^p_\gamma$ for $1<p<\infty$.
\end{corollary}

\begin{proof}
For $1<p\le2$ use Marcinkiewicz interpolation. Put $\check K(z',z'')=\overline{K(-z',z'')}$. Since $m_{y',x'}=m_{x',y'}$ and $T^xK(y)=\overline{T^y\check K(x)}$, the adjoint $T^*$ is associated with a kernel of the same form, and it is bounded on $L^2_\gamma$. Applying the first part to $T^*$ gives the case $p>2$ by duality.
\end{proof}

\begin{corollary}\label{cor:commutator}
Let $m\ge1$, let $L$ be even in each $z_i''$, and assume that $L_k(z)=z_kL(z)$ satisfies \eqref{K1}--\eqref{K3} for $1\le k\le m$. Let $A\in\mathrm{Lip}(\R^m)$. Then the kernel $T^yL(x)(A(x')-A(y'))$ has an associated operator $[A,T_L]$ that is bounded on $L^p_\gamma$, $1<p<\infty$, and of weak type $(1,1)$, with norm $\lesssim\norm{\nabla A}_\infty$.
\end{corollary}

\begin{proof}
We have $A(x')-A(y')=\sum_{k\le m}(x_k-y_k)m_{x',y'}\partial_kA$, and $(x_k-y_k)T^yL(x)=T^yL_k(x)$ for $k\le m$, because $T^y$ is an ordinary translation in $x'$.
\end{proof}

\section{Open problems}\label{sec:open}

\begin{problem}[General coefficients]\label{prob:general}
Prove $L^2_\gamma$ bounds for general $a_i\in L^\infty(\D)$ and non-integer $\gamma$. This includes the purely multi-axial case $m=0$, in which no Euclidean variable is available. A Bessel substitute for \cite[Lemma 3]{ChristJourne87} must take into account the lifted distance $|z^\alpha(x,y)|=|(x'-y',(x'',y'')_\alpha)|$, which is what the dyadic pieces $T^yK_j$ see. A natural candidate is
\begin{align*}
&\int\!\!\iint\E_{\Pi_\gamma}\Big[\mathbf 1_{\{|z^\alpha(x,y)|\le R,\,|z^{\alpha'}(x,y')|\le R,\,|z^\beta(y,y')|<r\}}\big|m^\alpha_{x,y}a-m^{\alpha'}_{x,y'}a\big|^2\Big]\dmu(y)\,\dmu(y')\,\dmu(x)\\
&\lesssim\Big(\frac rR\Big)^{\theta}r^{Q_\gamma}R^{Q_\gamma}\norm a_{L^2_\gamma}^2 ,
\end{align*}
where $\Pi_\gamma$ is the product over the Bessel variables of the three-point angular laws given by the addition formula for the generalized translation. For integer $\gamma$ this follows from \cite[Lemma 3]{ChristJourne87} by lifting, with $\theta=2/3$. For real $\gamma$, a possible route is a Fourier--Bessel representation of the left-hand side as $\int|\FB a|^2\mathcal M(|\xi|)\,\dmu$.
\end{problem}

\begin{problem}[Partial dependence]
For $m\ge1$, treat coefficients depending on $x'$ and on some of the Bessel variables.
\end{problem}


\begin{thebibliography}{99}

\bibitem{Bui25}
T.~A.~Bui,
Hardy spaces, Campanato spaces and higher order Riesz transforms associated with Bessel operators,
preprint, arXiv:2504.11758, 2025.

\bibitem{ChristJourne87}
M.~Christ and J.-L.~Journ\'e,
Polynomial growth estimates for multilinear singular integral operators,
\emph{Acta Math.} \textbf{159} (1987), 51--80.

\bibitem{CoifmanWeiss71}
R.~R.~Coifman and G.~Weiss,
\emph{Analyse harmonique non-commutative sur certains espaces homog\`enes},
Lecture Notes in Math. 242, Springer, Berlin, 1971.

\bibitem{EkinciogluOzkin97}
I.~Ekincioglu and I.~K.~Ozkin,
On higher order Riesz transformations generated by generalized shift operator,
\emph{Turkish J. Math.} \textbf{21} (1997), 51--60.

\bibitem{EkinciogluSerbetci05}
I.~Ekincioglu and A.~Serbetci,
On weighted estimates of high-order Riesz--Bessel transformations generated by the generalized shift operator,
\emph{Acta Math. Sin. (Engl. Ser.)} \textbf{21} (2005), 53--64.

\bibitem{GrafakosHonzik12}
L.~Grafakos and P.~Honz\'ik,
A weak-type estimate for commutators,
\emph{Int. Math. Res. Not. IMRN} \textbf{2012} (2012), no.~20, 4785--4796.

\bibitem{Guliyev03}
V.~S.~Guliyev,
On maximal function and fractional integral, associated with the Bessel differential operator,
\emph{Math. Inequal. Appl.} \textbf{6} (2003), 317--330.

\bibitem{KipriyanovKlyuchantsev70}
I.~A.~Kipriyanov and M.~I.~Klyuchantsev,
On singular integrals generated by the generalized shift operator II,
\emph{Sib. Mat. Zh.} \textbf{11} (1970), 1060--1083.

\bibitem{Lai26}
X.~Lai,
Weak type $(1,1)$ estimates for higher order Christ--Journ\'e commutators,
preprint, arXiv:2612.01922, 2026.

\bibitem{Levitan51}
B.~M.~Levitan,
Expansion in Fourier series and integrals with Bessel functions,
\emph{Uspekhi Mat. Nauk} \textbf{6} (1951), no.~2, 102--143.

\bibitem{Seeger14}
A.~Seeger,
A weak type bound for a singular integral,
\emph{Rev. Mat. Iberoam.} \textbf{30} (2014), 961--978.

\bibitem{SeegerSmartStreet19}
A.~Seeger, C.~K.~Smart and B.~Street,
Multilinear singular integral forms of Christ--Journ\'e type,
\emph{Mem. Amer. Math. Soc.} \textbf{257} (2019), no.~1231.

\end{thebibliography}
\end{document}